\documentclass[12pt]{article}
\usepackage{epic,eepic,epsf,epsfig}
\usepackage{amsmath}
\usepackage{amssymb}
\usepackage{amsbsy}

\usepackage{amsfonts}%,srcltx}
\newtheorem{theorem}{Theorem}[section]%
\newtheorem{cor}[theorem]{Corollary}%

\def\f{\noindent}

\newcommand{\qed}{\mbox{\raisebox{0.7ex}{\fbox{}}} \vspace{4truemm}}
\def\demo{\f {\bf Proof.}\hskip10pt}

\begin{document}

\baselineskip 16pt

\title{ \vspace{-1.2cm}
On a finite group in which every non-supersolvable maximal subgroup is a QTI-subgroup
\thanks{\scriptsize This work was supported in part by NSFC (12571024) and Shandong Provincial Natural Science Foundation, China (ZR2017MA022).
\newline
 \hspace*{0.5cm} \scriptsize $^{\ast\ast}$Corresponding
  author.\newline
 \hspace*{0.5cm} \scriptsize{E-mail addresses:} jtshi2005@pku.org.cn\,(J. Shi),\,lifh2026@s.ytu.edu.cn\,(F. Li).}}

\author{Jiangtao Shi\,$^{\ast\ast}$,\,\,Fanghua Li\\
\\
{\small{\em School of Mathematics and Information Sciences,
Yantai University, Yantai 264005, P.R. China}}}

\date{ }

\maketitle \vspace{-.8cm}

\begin{abstract}
We provide a complete characterization of a finite group $G$ in which every non-supersolvable
maximal subgroup is a QTI-subgroup. Moreover, we obtain a complete description of a finite group $G$ of even order in which every non-supersolvable maximal subgroup of even order (or non-nilpotent maximal subgroup
of even order) is a QTI-subgroup.

\medskip
\f {\bf Keywords:} non-supersolvable maximal subgroup; QTI-subgroup; TI-subgroup; CC-subgroup; non-nilpotent maximal subgroup of even order\\
{\bf MSC(2020):} 20D10; 20E28
\end{abstract}

\section{Introduction}\label{s1}
In this paper all groups are assumed to be finite. As a generalization of the concept of TI-subgroups, Qian and Tang {\rm\cite{qian}} introduced
the definition of QTI-subgroups. Let $G$ be a group and $H$ a subgroup of $G$. Then $H$ is termed to be a QTI-subgroup of $G$ if $C_G(x)\leq N_G(H)$
for each $x\in H\backslash\{1\}$. Note that a TI-subgroup of $G$ is also a QTI-subgroup but a QTI-subgroup of $G$ might not be a TI-subgroup.
In {\rm\cite[Theorem 3.5]{lu2013}} Lu, Pang and Zhong showed that every non-nilpotent maximal subgroup of a group $G$ is a QTI-subgroup if and only if
every non-nilpotent maximal subgroup of $G$ is normal. In {\rm\cite[Theorem 1.2]{chen}} Chen and Zhao investigated the structure of a group in which every non-abelian
maximal subgroup is a QTI-subgroup.

For TI-subgroups, Shi {\rm\cite[Theorem 1.1]{shi2023}} characterized a group $G$ in which every non-nilpotent maximal subgroup of order divisible by $p$ is
a TI-subgroup for any fixed prime divisor $p$ of $|G|$. Furthermore, let $A$ and $G$ be groups such that $A$ acts coprimely on $G$ by automorphisms, let $p$ be any
fixed prime divisor of $|G|$. Xu, Shi and Shan {\rm\cite[Theorem 1.2]{xushishan}} investigated the structure of a group $G$ in which every non-nilpotent maximal
$A$-invariant subgroup of order divisible by $p$ is a TI-subgroup. Moreover, Shi and Shan {\rm\cite[Theorem 1.1]{shishan2025}} described the group $G$ in which every non-abelian maximal
$A$-invariant subgroup of order divisible by $p$ is a TI-subgroup. Recently, Shi and Li {\rm\cite[Theorem 1.8]{shili2026}} provided a
complete characterization of a group $G$ in which every non-supersolvable maximal subgroup of order divisible by $q$ is a TI-subgroup, $q$ is the smallest prime divisor of $|G|$.

As further generalizations of above research, we first investigate the structure of a group in which every non-supersolvable maximal subgroup is a QTI-subgroup
and we have the following result, the proof of which is given in Section~\ref{s2}.

\begin{theorem}\ \ \label{th1}  Every non-supersolvable maximal subgroup of a group $G$ is a QTI-subgroup if and only if one of the following statements holds.

$(1)$ Every non-supersolvable maximal subgroup of $G$ is a TI-subgroup;

$(2)$ $G\cong PSL(2,2^n)$, $n$ is a prime;

$(3)$ $G\cong Sz(q)$, $q=2^{2n+1}$ and $2n+1$ is a prime.
\end{theorem}

The following corollary is a direct consequence of Theorem~\ref{th1} and {\rm\cite[Theorem 1.1]{shili2026}}.

\begin{cor}\ \ \label{th2} Every non-supersolvable maximal subgroup of $G$ is a QTI-subgroup if and only if one of the following statements holds.

$(1)$ every non-supersolvable maximal subgroup of $G$ is normal;

$(2)$ $G={Z_p}^m\rtimes(Q_8\rtimes H)$ is a Frobenius group with kernel ${Z_p}^m$ and complement $Q_8\rtimes H$, where $m>1$, $p$ is the largest prime divisor of $|G|$, $H$ is a cyclic group of odd order, $Q_8\rtimes H$ acts irreducibly on ${Z_p}^m$ by conjugation and $[Q_8,H]\neq 1$, every non-cyclic maximal subgroup of  $Q_8\rtimes H$ contains $Q_8$, every cyclic maximal subgroup of $Q_8\rtimes H$ is a conjugate of $Z(Q_8)\times H$ and ${Z_p}^m\rtimes(Z(Q_8)\times H)$ is supersolvable.

$(3)$ $G\cong PSL(2,2^n)$, $n$ is a prime;

$(4)$ $G\cong Sz(q)$, $q=2^{2n+1}$ and $2n+1$ is a prime.
\end{cor}

Arguing as in proof of Theorem~\ref{th1}, considering non-supersolvable maximal subgroups of even order, we obtain the following result.

\begin{theorem}\ \ \label{th3} Let $G$ be a group of even order. Then every non-supersolvable maximal subgroup of $G$ of even order is a QTI-subgroup if and only if one of the following statements holds.

$(1)$ Every non-supersolvable maximal subgroup of $G$ of even order is a TI-subgroup;

$(2)$ $G\cong PSL(2,2^n)$, $n$ is a prime;

$(3)$ $G\cong Sz(q)$, $q=2^{2n+1}$ and $2n+1$ is a prime.
\end{theorem}

Combining Theorem~\ref{th3} and {\rm\cite[Theorem 1.8]{shili2026}} together, the following corollary emerges.

\begin{cor}\ \ \label{th4} Let $G$ be a group of even order. Then every non-supersolvable maximal subgroup of $G$ of even order is a QTI-subgroup if and only if one of the following statements holds.

$(1)$ Every non-supersolvable maximal subgroup of $G$ of even order is normal;

$(2)$ $G={Z_p}^m\rtimes(Q_8\rtimes H)$ is a Frobenius group with kernel ${Z_p}^m$ and complement $Q_8\rtimes H$, where $m>1$, $p$ is the largest prime divisor of $|G|$, $H$ is a cyclic group of odd order, $Q_8\rtimes H$ acts irreducibly on ${Z_p}^m$ by conjugation and $[Q_8,H]\neq 1$, every non-cyclic maximal subgroup of  $Q_8\rtimes H$ contains $Q_8$, every cyclic maximal subgroup of $Q_8\rtimes H$ is a conjugate of $Z(Q_8)\times H$ and ${Z_p}^m\rtimes(Z(Q_8)\times H)$ is supersolvable.

$(3)$ $G\cong PSL(2,2^n)$, $n$ is a prime;

$(4)$ $G\cong Sz(q)$, $q=2^{2n+1}$ and $2n+1$ is a prime.
\end{cor}

Considering non-nilpotent maximal subgroups of even order, we have the following result, the proof of which is given in Section~\ref{s3}.

\begin{theorem}\ \ \label{th5} Let $G$ be a group of even order. Then every non-nilpotent maximal subgroup of $G$ of even order
is a QTI-subgroup if and only if every non-nilpotent maximal subgroup of $G$ of even order is a TI-subgroup.
\end{theorem}

The following corollary is a direct consequence of Theorem~\ref{th5} and {\rm\cite[Corollary 1.3]{shi2023}}.

\begin{cor}\ \ \label{th6} Let $G$ be a group of even order. Then every non-nilpotent maximal subgroup of $G$ of even order is a QTI-subgroup if and only if every non-nilpotent maximal subgroup of $G$ of even order is normal.
\end{cor}

Arguing as in proof of Theorem~\ref{th5}, considering non-abelian maximal subgroups of even order, we get the following result.

\begin{theorem}\ \ \label{th7} Let $G$ be a group of even order. Then every non-abelian maximal subgroup of $G$ of even order
is a QTI-subgroup if and only if every non-abelian maximal subgroup of $G$ of even order is a TI-subgroup.
\end{theorem}

Combining Theorem~\ref{th7} and {\rm\cite[Corollary 1.2]{shishan2025}}, the following corollary obviously holds.

\begin{cor}\ \ \label{th8} Let $G$ be a group of even order. Then every non-abelian maximal subgroup of $G$ of even order
is a QTI-subgroup if and only if one of the following statements holds.

$(1)$ every non-abelian maximal of $G$ of even order is normal;

$(2)$ $G={Z_r}^n\rtimes R$ is a Frobenius group with kernel ${Z_r}^n$ and complement $R$, where $r\neq 2$ and $n>1$, $R$ is a maximal subgroup of $G$ that is a direct product of a generalized quaternion group and a cyclic group of odd order.
\end{cor}

\section{Proof of Theorem~\ref{th1}}\label{s2}

\demo We only need to prove the necessity part.

Assume that $G$ has a non-supersolvable maximal subgroup $H$ such that $H$ is not a TI-subgroup of $G$. Then $H$ is not normal in $G$. By the maximality of $G$,
$H=N_G(H)$. One has $C_G(x)\leq N_G(H)=H$ for each $x\in H\backslash\{1\}$. It follows that $H$ is a CC-subgroup of $G$. Note that $H$ is non-supersolvble. By
{\rm\cite[Theorem A]{arad}}, $G$ only might be the following five cases.

(1) $H$ is non-nilpotent of even order and one of the following holds.

$(a)$ $G$ is a Frobenius group with complement $H$;

$(b)$ $G\cong PSL(2,2^n)$, $n\geq 2$ and $H$ is solvable;

$(c)$ $G\cong Sz(q)$, $q=2^{2n+1}$, $n\geq 1$ and $H$ is solvable.

(2) $H$ is non-nilpotent of odd order and one of the following holds.

$(a)$ $G$ is a solvable Frobenius group with complement $H$;

$(b)$ $G\cong PSL(2,q)$, $q\equiv 3\,({\rm mod}\, 4)$, $H$ is solvable of odd order $\frac{q(q-1)}{2}$.

Since $H$ is not a TI-subgroup of $G$, $H$ cannot be a complement of a Frobenius group. Then $G$ does not belong to Cases (1)$(a)$ and (2)$(a)$.

Note that if $G$ is a non-abelian simple group then every non-supersolvable maximal subgroup of $G$ is a CC-subgroup of $G$ by the hypothesis.

$(i)$ Suppose $G\cong PSL(2,2^n)$, $n\geq 2$ and $H$ is solvable.

When $n\geq 4$ is a composite number. Let $m$ be the largest proper divisor of $n$, $m\geq 2$. By {\rm\cite{{DIC}}, $G$ has a non-supersolvable maximal subgroup $PSL(2,2^m)$.
However, $PSL(2,2^m)$ is non-solvable, which contradicts that $H$ is solvable.

When $n$ is a prime. By {\rm\cite{{DIC}}, $G$ has only one conjugacy class of non-supersolvable maximal subgroups that are normalizers of Sylow 2-subgroups of $G$
of order $2^n(2^n-1)$. It is easy to see that all of them are QTI-subgroups of $G$.

$(ii)$ Suppose $G\cong Sz(q)$, $q=2^{2n+1}$, $n\geq 1$ and $H$ is solvable.

When $2n+1\geq 9$ is a composite number. Let $2m+1$ be the largest proper divisor of $2n+1$, $2m+1\geq 3$. By {\rm\cite{SUZ}}, $G$ has a non-supersolvable maximal subgroup $Sz(q_0)$,
where $q_0=2^{2m+1}$. Since $Sz(q_0)$ is non-solvable, this contradicts that $H$ is solvable.

When $2n+1\geq 3$ is a prime. By {\rm\cite{SUZ}}, $G$ has only one conjugacy class of non-supersolvable maximal subgroups that are normalizers of Sylow 2-subgroups of
$G$ of order $q^2(q-1)$ and all of them are QTI-subgroups of $G$.

$(iii)$ Suppose $G\cong PSL(2,q)$, $q\equiv 3\,({\rm mod}\, 4)$, $H$ is solvable of odd order $\frac{q(q-1)}{2}$.

Let $q=r^f$, $r$ is an odd prime and $f\geq 1$ is an odd number.

When $f\geq 9$ is a composite number. Let $m$ be the largest proper divisor of $f$, $m\geq 3$. By {\rm\cite{{DIC}}, $G$ has a non-supersolvable maximal subgroup $PSL(2,r^m)$. Note that
$PSL(2,r^m)$ is non-solvable, it is not a CC-subgroup of $G$ since $H$ is solvable.

When $f\geq 3$ is a prime. If $r\geq 5$. Then $G$ has a non-supersolvable maximal subgroup $PSL(2,r)$ by {\rm\cite{{DIC}}. Since $PSL(2,r)$ is non-solvable, it is not a CC-subgroup of $G$, either.
If $r=3$. Then $G$ has a non-supersolvable maximal subgroup $A_4$ by {\rm\cite{{DIC}}. However, $A_4$ is not a CC-subgroup of $G$ since $H$ has odd order.

When $f=1$, that is $q=r$ is an odd prime. For any $r\geq 7$, one of $A_4$, $S_4$ and $S_5$ is always a non-supersolvable maximal subgroup of $G$ of even order
by {\rm\cite{{DIC}}. However, all of $A_4$, $S_4$ and $S_5$ are not CC-subgroups of $G$ since $H$ has odd order.

All above arguments imply that if $G$ has a non-supersolvable maximal subgroup being not a TI-subgroup then $G\cong PSL(2,2^n)$ ($n$ is a prime) or
$G\cong Sz(q)$ ($q=2^{2n+1}$ and $2n+1$ is a prime).\hfill\qed

\section{Proof of Theorem~\ref{th5}}\label{s3}

\demo We also only need to prove the necessity part.

Assume that $G$ has a non-nilpotent maximal subgroup $L$ of even order being not a TI-subgroup. Arguing as in proof of Theorem~\ref{th1},
$L$ is a CC-subgroup of $G$ of even order and we only need to analyze the following two cases.

(1) $L$ is non-nilpotent of even order and one of the following holds.

$(a)$ $G\cong PSL(2,2^n)$, $n\geq 2$ and $L$ is solvable;

$(b)$ $G\cong Sz(q)$, $q=2^{2n+1}$, $n\geq 1$ and $L$ is solvable.

First, suppose $G\cong PSL(2,2^n)$, $n\geq 2$ and $L$ is solvable.

Arguing as in proof of Theorem~\ref{th1}, $n$ cannot be a composite number.

When $n$ is a prime, $G$ has a non-nilpotent maximal
subgroup being isomorphic to $D_{2(2^n-1)}$ by {\rm\cite{{DIC}}. Obviously, $D_{2(2^n-1)}$ has even order. However, $D_{2(2^n-1)}$ is not a QTI-subgroup of $G$ since the centralizer of the element
of order 2 in $D_{2(2^n-1)}$ is not contained in $D_{2(2^n-1)}$.

Next suppose $G\cong Sz(q)$, $q=2^{2n+1}$, $n\geq 1$ and $L$ is solvable.

Arguing as in proof of Theorem~\ref{th1}, $2n+1$ cannot be a composite number, either.

When $2n+1$ is a prime. By {\rm\cite{SUZ}}, $D_{2(q-1)}$ is a non-nilpotent maximal subgroup of $G$ of even order but it is
not a QTI-subgroup of $G$.

Therefore, one has that every non-nilpotent maximal subgroup of $G$ of even order is a TI-subgroup.\hfill\qed

\end{document}